\documentclass[11pt]{article}
\usepackage{inputenc}
\usepackage[colorlinks=true, bookmarksnumbered=true, bookmarksopen=true,
bookmarksopenlevel=3, pdfstartview=FitH, linkcolor=cyan, pdfmenubar=true,
pdftoolbar=true, bookmarks=true,citecolor=cyan, urlcolor=magenta,
filecolor=cyan,menucolor=black,plainpages=false,pdfpagelabels]{hyperref}
\usepackage[lmargin=2cm,tmargin=2cm,bmargin=2cm,rmargin=2cm]{geometry}
\usepackage{lineno,hyperref}
\usepackage{amsfonts}
\usepackage{amsmath,amssymb}
\usepackage{mathtools}
\usepackage{color}
\usepackage{amsmath,amssymb}
\usepackage{amsthm}
\usepackage{amsfonts}
\usepackage{tikz}
\usepackage{pstricks}
\usepackage{pstricks-add}
\usepackage{pst-all,pst-math,pst-plot}
\usepackage{textcomp}
\usepackage{graphicx,color}
\usepackage{graphicx}
\usepackage{fancyhdr,ifthen}

\usetikzlibrary{matrix}

\newtheorem{theorem}{Theorem}[section]
\newtheorem{lemma}[theorem]{Lemma}
\newtheorem{corollary}[theorem]{Corollary}

\newtheorem{remark}[theorem]{Remark}

\numberwithin{equation}{section}

\newcommand{\R}{\mathbb{R}}

\allowdisplaybreaks

\begin{document}
\title{A note on global regularity for a modified critical\\dissipative SQG equation\\
\vspace{0.4cm}}
\author{
{Caifeng Liu$^1$}, {Wanwan Zhang$^2$} {\thanks{{Corresponding author. }\newline
{E-mail addresses: liucaifeng@jxufe.edu.cn (C. F. Liu),
zhangww@jxnu.edu.cn (W. W. Zhang).}
}}\\
\\
{\small $^{1}$ Department of Mathematics, Jiangxi University of Finance and Economics,} \\
{\small {Nanchang 330013, Jiangxi, P. R. China.}}\\
{\small $^{2}$ School of Mathematics and Statistics, Jiangxi Normal University, } \\
{\small {Nanchang, 330022, Jiangxi, P. R. China.}}
}
\date{}
\maketitle
\begin{abstract}
We use nonlinear maximum principles to prove global regularity for the modified
critical dissipative surface quasi-geostrophic equation on the two-dimensional
torus, with the dissipation $\Lambda^\alpha$ and velocity
$u=\Lambda^{\alpha-1}\mathcal R^\perp\theta$, for
$\alpha\in(0,1)\cup(1,2)$. The proof extends Caselli's argument for
critical SQG to both regular and singular velocity laws.
The singular integral representation of the fractional Leibniz
commutator yields two pointwise estimates involving Caffarelli--Silvestre
extensions of complementary orders. These estimates allow us to propagate
a H\"older seminorm of the initial data and then obtain a uniform-in-time
gradient bound.
\
\vspace{0.2cm}


\vspace{0.2cm}

\end{abstract}
\tableofcontents

\
\setlength{\headheight}{14.5pt} \setlength{\headwidth}{\textwidth} %
\pagestyle{fancy} \fancyhf{} \renewcommand{\headrulewidth}{0pt}
\chead{\ifthenelse{\isodd{\value{page}}}{Modified critical dissipative SQG}{Caifeng Liu, Wanwan Zhang}} \rhead{\thepage}
\newpage

\section{Introduction and main result}
\hskip\parindent
We study the modified critical dissipative surface quasi-geostrophic (SQG)
equation on the torus $\mathbb T^2=(\mathbb R/2\pi\mathbb Z)^2$:
\begin{equation}\label{M-SQG}
 \begin{cases}
 \partial_t\theta+u\cdot\nabla\theta+\Lambda^\alpha\theta=0,
       & (x,t)\in\mathbb T^2\times(0,\infty),\\
 u=\Lambda^{\alpha-1}\mathcal R^\perp\theta,\\
 \theta(x,0)=\theta_0(x), & x\in\mathbb T^2,
 \end{cases}
\end{equation}
where $\alpha\in(0,1)\cup(1,2)$ and
$\mathcal R^\perp=(-\mathcal R_2,\mathcal R_1)$.
For $k\in\mathbb Z^2\setminus\{0\}$, we use the Fourier multipliers
\[
 \widehat{\Lambda^\sigma f}(k)=|k|^\sigma\widehat f(k),\qquad
 \widehat{\mathcal R_j f}(k)=-i\,\frac{k_j}{|k|}\widehat f(k),
 \qquad j=1,2.
\]
Here $\Lambda=(-\Delta)^{1/2}$ and $\mathcal R_j$ are the periodic Riesz
transforms \cite{[Duoandikoetxea]}. We set the zero modes of the Riesz transforms and of
nonzero powers of $\Lambda$ to zero and take $\Lambda^0=I$.
In particular, $u$ is divergence free and has zero spatial mean. The
mean of $\theta$ is conserved.

At $\alpha=1$, system \eqref{M-SQG} reduces to the critical dissipative SQG equation
\begin{equation}\label{SQG}
 \begin{cases}
 \partial_t\theta+u\cdot\nabla\theta+\Lambda\theta=0,
       & (x,t)\in\mathbb T^2\times(0,\infty),\\
 u=\mathcal R^\perp\theta,\\
 \theta(x,0)=\theta_0(x), & x\in\mathbb T^2.
 \end{cases}
\end{equation}
The SQG model arises in the study of rotating fluids \cite{[Constantin-Majda-Tabak],[Maida-Bertozzi]}.
In \eqref{M-SQG}, the map from $\theta$ to $u$ gains $1-\alpha$ derivatives
when $0<\alpha<1$ and loses $\alpha-1$ derivatives when $1<\alpha<2$
(see also \cite{[Chae-Constantin-Cordoba-Gancedo-Wu]}). In both regimes the transport and dissipation terms
have the same scaling. Indeed, on $\mathbb R^2$ the rescaling
\[
 \theta_\lambda(x,t)=\theta(\lambda x,\lambda^\alpha t),\qquad
 u_\lambda(x,t)=\lambda^{\alpha-1}u(\lambda x,\lambda^\alpha t)
\]
preserves the equation and the $L^\infty$ norm of $\theta$ for every $\lambda>0$. On the fixed
torus, positive integer dilations preserve periodicity for arbitrary data.

For critical SQG, Constantin, C\'ordoba and Wu \cite{[Constantin-Cordoba-Wu]} proved global regularity
for data sufficiently small in $L^\infty$. Later, Kiselev, Nazarov and Volberg
\cite{[Kiselev-Nazarov-Volberg]} treated arbitrary smooth periodic data by constructing a modulus of
continuity preserved by the flow. Caffarelli and Vasseur \cite{[Caffarelli-Vasseur]} established
regularity for weak solutions using De Giorgi iteration. See also the
alternative argument of Kiselev and Nazarov \cite{[Kiselev-Nazarov]}.
Constantin and Vicol \cite{[Constantin-Vicol]} developed nonlinear maximum principles for
nonlocal dissipative operators. Constantin, Tarfulea and Vicol \cite{[Constantin-Tarfulea-Vicol]}
used finite differences to control H\"older seminorms in the forced
critical SQG equation. More recently, Caselli \cite{[Caselli]} gave a short proof of global regularity
for the unforced critical equation using a pointwise identity for the
Leibniz commutator of the half-Laplacian due to Caselli and Gennaioli \cite{[Caselli-Gennaioli]}.

For the modified critical dissipative SQG equation on $\mathbb R^2$, Constantin, Iyer and Wu \cite{[Constantin-Iyer-Wu]}
obtained global regularity at positive times for $L^2$ initial data in
the range $0<\alpha<1$. Miao and Xue \cite{[Miao-Xue]} proved global well-posedness
for $H^m(\mathbb R^2)$ data with $m>2$ throughout $0<\alpha<2$. Their
modulus-of-continuity argument also gives a uniform Lipschitz bound.

Our aim is to give a direct proof in the periodic setting that treats
both velocity regimes in the same way. 
The main difficulty in extending \cite{[Caselli]} is that, for $s=\alpha/2\ne1/2$, the Caffarelli--Silvestre extension
operators $\mathcal{P}_z^{(s)}$ do not form a semigroup in $z$. We use the singular
integral formula for the commutator instead. The extension of order $s$
controls the dissipative term, while the extension of order $1-s$ gives
a decomposition of the velocity adapted to its Fourier multiplier.

\begin{theorem}\label{Global-Regularity}
Let $\alpha\in(0,1)\cup(1,2)$. For every
$\theta_0\in C^\infty(\mathbb T^2)$, system (1.1) admits a global solution
$\theta\in C^\infty(\mathbb T^2\times[0,\infty))$ satisfying
\[
 \sup_{t>0}\|\nabla\theta(t)\|_{L^\infty}
 \le C\bigl(\alpha,\|\theta_0\|_{L^\infty},
                    \|\nabla\theta_0\|_{L^\infty}\bigr).
\]
\end{theorem}
The proof of Theorem \ref{Global-Regularity} is outlined as follows.
We first establish the key estimates on the Leibniz commutator for the fractional Laplacian involving the (modified) Caffarelli-Silvestre extension (see Lemma \ref{Key}). As a consequence, we derive both the finite difference and gradient estimates needed for the global regularity argument (see Corollary \ref{main-estimate}).
From here, the proof of Theorem \ref{Global-Regularity} is then straightforward. We first try to obtain a closed maximum principle for the finite difference $\frac{|\tau_h\theta(x,t)|^2}{|h|^{2\beta}}$ for sufficiently small $0<\beta<1$, which propagates the $C^\beta$ seminorm of the initial data (see \eqref{Holder-Control}). Finally, a suitable maximum principle argument for $|\nabla\theta|^2$ yields a uniform Lipschitz bound, and a standard continuation criterion in time concludes the proof.
\medskip

\noindent\textbf{Notation.}
Positive constants may vary from line to line. Subscripts indicate
parameter dependence. Unless otherwise stated, all norms are taken on
$\mathbb T^n$. We identify periodic functions with their $2\pi$-periodic
extensions when integrating against kernels on $\mathbb R^n$. For $r\ge0$,
we use the equivalent Sobolev norm
$\|f\|_{H^r}=\|f\|_{L^2}+\|\Lambda^r f\|_{L^2}$.
For $0<\beta<1$, we set
\begin{align*}
[f]_{C^\beta}=\sup_{x\in\mathbb T^n,\,h\in\mathbb R^n\setminus\{0\}}
\frac{|f(x+h)-f(x)|}{|h|^\beta}.
\end{align*}

For $p,q>0$, let $\Gamma(p)=\int_0^\infty t^{p-1}e^{-t}\,dt$ and
$B(p,q)=\int_0^1 t^{p-1}(1-t)^{q-1}\,dt=\Gamma(p)\Gamma(q)/\Gamma(p+q)$.
We use the identities
\begin{equation}\label{Beta-Identity-1}
 \int_0^\infty\frac{t^{p-1}}{(c+t)^{p+q}}\,dt
 =\frac{B(p,q)}{c^q},\qquad c>0,
\end{equation}
\begin{equation}\label{Beta-Identity-2}
 \frac{1}{\beta^p\gamma^q}=\frac{1}{B(p,q)}
 \int_0^1\frac{t^{p-1}(1-t)^{q-1}}{[t\beta+(1-t)\gamma]^{p+q}}\,dt,
 \qquad \beta,\gamma>0.
\end{equation}
Finally, $\omega_{n-1}=2\pi^{n/2}/\Gamma(n/2)$ denotes the surface area
of the unit sphere in $\mathbb R^n$.
\section{Preliminaries}\label{Preliminaries}
We first give the local well-posedness and Beale-Kato-Majda-type blow-up criterion for the equation \eqref{M-SQG}. The similar result for the whole plane $\mathbb{R}^2$ was established in \cite{[Miao-Xue]} (see Propositions 4.1 and 4.2 there). The proof of the periodic case is almost analogous to that in the whole plane case, so we omit the details of the proof here.
\begin{lemma}\label{local}
Let $\alpha\in(0,2)$ and $m>2$. For every $\theta_0\in H^m(\mathbb{T}^2)$, there exists a $T>0$ depending only on $\alpha$ and $\|\theta_0\|_{H^m}$ such that \eqref{M-SQG} admits a unique solution $\theta\in C([0,T]; H^m)\cap L^2([0,T];H^{m+\frac{\alpha}{2}})$.
Moreover, let $T_\ast>0$ be the maximal existence time of $\theta$ in $C([0,T]; H^m)\cap L^2([0,T];H^{m+\frac{\alpha}{2}})$. If $T_\ast<\infty$,  then we necessarily have
\begin{eqnarray*}
\int_0^{T_\ast}\|\nabla\theta(t)\|^\alpha_{L^\infty}dt=\infty.
\end{eqnarray*}
\end{lemma}
We shall also need some bounds of the fractional Poisson kernel.
Let $n\geq2$ and $s\in(0,1)$. For $f\in C^\infty(\mathbb{T}^n)$, we denote its Caffarelli-Silvestre extension \cite{[Caffarelli-Silvestre]} to $\mathbb{T}^n\times[0,+\infty)$ by $\mathcal{P}^{(s)}_zf$.
The Euclidean fractional Poisson kernel in dimension $n$ is given by
\begin{align*}
P^{(s)}_z(y)
=\frac{\Gamma(s+\frac{n}{2})}{\pi^{\frac{n}{2}}\Gamma(s)}\frac{z^{2s} }{(|y|^2+z^2)^{s+\frac{n}{2}}}.
\end{align*}
The periodic fractional Poisson kernel on $\mathbb{T}^n$ is its periodization
\begin{align*}
p^{(s)}_z(y)
=\sum_{k\in\mathbb{Z}^n}P^{(s)}_z(y+2\pi k).
\end{align*}
Then, for $f\in C^\infty(\mathbb{T}^n)$, we have
\begin{align}\label{Fractional-Poisson-kernel}
\mathcal{P}^{(s)}_zf(x)
=\int_{\mathbb{T}^n}p^{(s)}_z(x-y)f(y)dy=\int_{\mathbb{R}^n}P^{(s)}_z(x-y)f(y)dy.
\end{align}
Now we present some estimates for the fractional Poisson kernel.
\begin{lemma}\label{Estimate-Fractional-Poisson}
Let $s\in(0,1)$ and $f\in C^\infty(\mathbb{T}^n)$ with  $n\geq2$. For all $z>0$, we have
\begin{align}\label{Gradient-L-infinity-Poisson}
\|\nabla\mathcal{P}^{(s)}_{z}f\|_{L^\infty}
\leq\min\Big\{ C_{n,s} \frac{\|f\|_{L^\infty}}{z},C_{n,s,\beta}\frac{[f]_{C^\beta}}{z^{1-\beta}}\Big\},~{\rm for}~\beta\in(0,1),
\end{align}
and
\begin{align}\label{Velocity-L-infinity-Poisson-Com}
\|\nabla\Lambda^{2s-1}\mathcal{R}\mathcal{P}^{(1-s)}_zf\|_{L^\infty}
\leq \min\Big\{C_{n,s} \frac{\|f\|_{L^\infty}}{z^{2s}},C_{n,s,\beta} \frac{[f]_{C^\beta}}{z^{2s-\beta}}\Big\},~ {\rm for}~\beta\in(0,\min\{2s,1\}).
\end{align}
\end{lemma}
\begin{remark}
From the proof of the  estimate \eqref{Velocity-L-infinity-Poisson-Com} we can see that, for the case of $n=2$,
\begin{align}\label{Velocity-L-infinity-Poisson}
\|\nabla\Lambda^{2s-1}\mathcal{R}^\bot\mathcal{P}^{(1-s)}_zf\|_{L^\infty(\mathbb{T}^2)}
\leq \min\Big\{C_s \frac{\|f\|_{L^\infty}}{z^{2s}},C_{s,\beta} \frac{[f]_{C^\beta}}{z^{2s-\beta}}\Big\}.
\end{align}
\end{remark}
At the end of this section, we compute the minimum of an auxiliary function.
\begin{lemma}\label{Auxiliary-Infimum}
Let $p>0$ and $q>0$. Then, for any $a,b>0$,
\begin{align*}
\inf_{z>0}\Big(az^p+\frac{b}{z^q}\Big)
=(p+q)\Big(\frac{a}{q}\Big)^{\frac{q}{p+q}}\Big(\frac{b}{p}\Big)^{\frac{p}{p+q}}.
\end{align*}
Moreover, the minimizer is
\begin{align*}
z_\ast=\Big(\frac{bq}{ap}\Big)^{\frac{1}{p+q}}.
\end{align*}
\end{lemma}
Consequently, we immediately have
\begin{corollary}
{\rm (1)} Let $\alpha\in(0,2)$. Then, for any $A,B>0$,
\begin{align}\label{Infimum-1}
\inf_{z>0}\Big(\sqrt{Az^{2-\alpha}}+\frac{B}{z^{\alpha}}\Big)
=\frac{2+\alpha}{2\alpha}\Big(\frac{2\alpha}{2-\alpha}\Big)^{\frac{2-\alpha}{2+\alpha}}A^{\frac{\alpha}{2+\alpha}}B^{\frac{2-\alpha}{2+\alpha}}.
\end{align}
Moreover, the infimum is obtained at
$z=\Big(\frac{2\alpha B}{(2-\alpha)\sqrt{A}}\Big)^{\frac{2}{2+\alpha}}$.

{\rm (2)} Let $\alpha\in(0,2)$ and $\beta<\alpha$. Then, for any $A,B>0$,
\begin{align}\label{Infimum-2}
\inf_{z>0}\Big(\sqrt{Az^{2-\alpha}}+\frac{B}{z^{\alpha-\beta}}\Big)
=\frac{2+\alpha-2\beta}{2(\alpha-\beta)}\Big(\frac{2(\alpha-\beta)}{2-\alpha}\Big)^{\frac{2-\alpha}{2+\alpha-2\beta}}A^{\frac{\alpha-\beta}{2+\alpha-2\beta}}B^{\frac{2-\alpha}{2+\alpha-2\beta}}.
\end{align}
Moreover, the infimum is obtained at
$z=\Big(\frac{2(\alpha-\beta) B}{(2-\alpha)\sqrt{A}}\Big)^{\frac{2}{2+\alpha-2\beta}}$.
\end{corollary}
The proofs of Lemmas \ref{Estimate-Fractional-Poisson} and \ref{Auxiliary-Infimum} will be given in the Appendix \ref{appendix}.
\section{Estimates on the Leibniz commutator and consequences}
\subsection{Key estimates on the Leibniz commutator}
Let $n\geq2$ and $s\in(0,1)$. For $f\in C^\infty(\mathbb{T}^n;\mathbb{R}^k)$ with an integer $k\geq1$, we define the Leibniz commutator $\Gamma_s(f)$ for the fractional Laplacian $\Lambda^{2s}$ as
\begin{eqnarray}\label{Leibniz-Commutator}
\Gamma_s(f)
:=
\begin{cases}
f\Lambda^{2s} f-\frac12\Lambda^{2s}(f^2),
&  \mbox{ $k=1,$ }\\
\displaystyle\sum^k_{l=1}\Big(f_l\Lambda^{2s} f_l-\frac12\Lambda^{2s}(f^2_l)\Big),
& \mbox{ $k\geq2~{\rm and}~f=(f_1,...,f_k).$ } \\
\end{cases}
\end{eqnarray}
It is well-known that, for $s\in(0,1)$ and $g\in C^\infty(\mathbb{T}^n;\mathbb{R})$, the fractional Laplacian $\Lambda^{2s}g$ can be represented as (see e.g., \cite{[Cordoba-Cordoba]} and also \cite{[Di Nezza-Palatucci-Valdinoci]})
\begin{align*}
\Lambda^{2s} g(x)
=C_{n,s}\sum_{k\in\mathbb{Z}^n}P.V.\int_{\mathbb{T}^n}\frac{g(x)-g(y)}{|x-y-2\pi k|^{n+2s}}dy=C_{n,s}P.V.\int_{\mathbb{R}^n}\frac{g(x)-g(y)}{|x-y|^{n+2s}}dy.
\end{align*}
Here we identify the periodic domain $\mathbb{T}^n$ with the closed Riemannian manifold endowed with its standard flat metric. Under this identification, the fractional Laplacian obtained by periodizing the fractional Laplacian on $\mathbb{R}^n$ coincides with the spectral fractional Laplacian on $\mathbb{T}^n$; see \cite{[Roncal-Stinga]}.
Consequently, the Leibniz commutator given by \eqref{Leibniz-Commutator} has a unified singular integral representation
\begin{align}\label{Singular-integral-representation}
\Gamma_s(f)
=\frac{C_{n,s}}{2}P.V.\int_{\mathbb{R}^n}\frac{|f(x)-f(y)|^2}{|x-y|^{n+2s}}dy.
\end{align}
The next lemma is our key estimates on the Leibniz commutator \eqref{Leibniz-Commutator} for fractional Laplacian.
\begin{lemma}\label{Key}
Let $n\geq2$ and $s\in(0,1)$. For $f\in C^\infty(\mathbb{T}^n;\mathbb{R}^k)$ with $k\geq1$, let $\mathcal{P}^{(s)}_z(f)(x)$ be its Caffarelli-Silvestre (componentwise) extension.
Then, for every $R,z>0$ and every $x\in\mathbb{T}^n$,
\begin{align}\label{Key-inequality-1}
\Gamma_s(f)(x)\geq C_{n,s}\frac{|f(x)-\mathcal{P}^{(s)}_{2R}f(x)|^2}{ R^{2s}},
\end{align}
\begin{align}\label{Key-inequality-2}
\Big|\Lambda^{2s-1}\mathcal{R}(f-\mathcal{P}^{(1-s)}_zf)(x)\Big|
\leq C_{n,s}\sqrt{z^{2-2s}\Gamma_s(f)(x)}.
\end{align}
\end{lemma}
\textbf{Proof.}
We note that
\begin{align*}
\int_{\mathbb{R}^n}P^{(s)}_z(x-y)dy
&=\frac{\Gamma(s+\frac{n}{2})}{\pi^{\frac{n}{2}}\Gamma(s)}z^{2s}
\int_{\mathbb{R}^n}\frac{dy}{(|x-y|^2+z^2)^{s+\frac{n}{2}}}\\
&=\frac{\Gamma(s+\frac{n}{2})}{\pi^{\frac{n}{2}}\Gamma(s)}\int_{\mathbb{R}^n}\frac{dy}{(1+|y|^2)^{s+\frac{n}{2}}}\\
&=\frac{2}{B(\frac{n}{2},s)}\int_0^\infty\frac{r^{n-1}}{(1+r^2)^{s+\frac{n}{2}}}dr\\
&=1,
\end{align*}
where we used the change of variables $r=\sqrt{\frac{\tau}{1-\tau}}$ in the last equality.
This identity along with \eqref{Fractional-Poisson-kernel}, the Cauchy-Schwarz inequality and \eqref{Singular-integral-representation} then implies that
\begin{align*}
\Big|f(x)-\mathcal{P}^{(s)}_{2R}f(x)\Big|^2
&=\Big|\int_{\mathbb{R}^n}P^{(s)}_{2R}(x-y)(f(x)-f(y))dy\Big|^2\\
&\leq\int_{\mathbb{R}^n}P^{(s)}_{2R}(x-y)|(f(x)-f(y)|^2dy\\
&=\frac{2^{2s}\Gamma(s+\frac{n}{2})}{\pi^{\frac{n}{2}}\Gamma(s)}R^{2s}\int_{\mathbb{R}^n}\frac{|(f(x)-f(y)|^2 }{(|x-y|^2+(2R)^2)^{s+\frac{n}{2}}}dy\\
&\leq\frac{2^{2s}\Gamma(s+\frac{n}{2})}{\pi^{\frac{n}{2}}\Gamma(s)} R^{2s}\int_{\mathbb{R}^n}\frac{|(f(x)-f(y)|^2 }{|x-y|^{n+2s}}dy\\
&\leq C_{n,s}R^{2s}\Gamma_s(f)(x),
\end{align*}
which proves \eqref{Key-inequality-1}.

Next we turn to the proof of \eqref{Key-inequality-2}.  We first compute the  Euclidean kernel of the operator $\Lambda^{2s-1}\mathcal{R}(I-\mathcal{P}^{(1-s)}_z)$. By virtue of the identity $\mathcal{R}\Lambda=-\nabla$, we write that
\begin{align*}
\Lambda^{2s-1}\mathcal{R}(I-\mathcal{P}^{(1-s)}_z)
=-\nabla\Lambda^{-(2-2s)}(I-\mathcal{P}^{(1-s)}_z).
\end{align*}
By the definition of the Riesz potential (see e.g., \cite{[Stein1970]}), the Euclidean kernel of $\Lambda^{-(2-2s)}$ is
\begin{align*}
\frac{\Gamma(\frac{n}{2}+s-1)}{2^{2-2s}\pi^{\frac{n}{2}}\Gamma(1-s)}\frac{1}{|y|^{n-2+2s}},
\end{align*}
To obtain the Euclidean convolution kernel of the operator $\Lambda^{-(2-2s)}\mathcal{P}^{(1-s)}_z$, we need to compute the convolution integral
\begin{align*}
\frac{}{}(|\cdot|^{-(n-2+2s)}\ast P^{(1-s)}_z)(y)
=\frac{\Gamma(1-s+\frac{n}{2})}{\pi^{\frac{n}{2}}\Gamma(1-s)}z^{2(1-s)}
\int_{\mathbb{R}^n}\frac{dw}{|y-w|^{n+2s-2}(|w|^2+z^2)^{\frac{n}{2}-s+1}}.
\end{align*}
Letting $(\beta,\gamma)=(|y-w|^2,|w|^2+z^2)$ and $(p,q)=(\frac{n}{2}+s-1,\frac{n}{2}-s+1)$ in the identity \eqref{Beta-Identity-2} along with the simple identity
\begin{align*}
t|y-w|^2+(1-t)(|w|^2+z^2)=|w-ty|^2+(1-t)(t|y|^2+z^2)
\end{align*}
yields that
\begin{align*}
&\int_{\mathbb{R}^n}\frac{dw}{|y-w|^{n+2s-2}(|w|^2+z^2)^{\frac{n}{2}-s+1}}\\
&=\frac{\Gamma(n)}{\Gamma(s+\frac{n}{2}-1)\Gamma(\frac{n}{2}-s+1)}
\int_{\mathbb{R}^n}\int_0^1\frac{t^{\frac{n}{2}+s-2}(1-t)^{\frac{n}{2}-s}}{[|w-ty|^2+(1-t)(t|y|^2+z^2)]^n}dtdw\\
&=\frac{\Gamma(n)\omega_{n-1}}{\Gamma(s+\frac{n}{2}-1)\Gamma(\frac{n}{2}-s+1)}
\int_0^1\frac{t^{\frac{n}{2}+s-2}}{(1-t)^{s-\frac{n}{2}}}\int_0^\infty\frac{r^{n-1}}{[r^2+(1-t)(t|y|^2+z^2)]^n}drdt\\
&=\frac{\Gamma(n)\omega_{n-1}}{\Gamma(s+\frac{n}{2}-1)\Gamma(\frac{n}{2}-s+1)}
\int_0^1\frac{t^{\frac{n}{2}+s-2}}{(1-t)^{s-\frac{n}{2}}}\frac{1}{2}\int_0^\infty\frac{\tau^{\frac{n}{2}-1}}{[\tau+(1-t)(t|y|^2+z^2)]^n}d\tau dt\\
&=\frac{\pi^{\frac{n}{2}}\Gamma(\frac{n}{2})}{\Gamma(s+\frac{n}{2}-1)\Gamma(\frac{n}{2}-s+1)}
\int_0^1\frac{t^{\frac{n}{2}+s-2}}{(1-t)^s(t|y|^2+z^2)^{\frac{n}{2}}}dt\\
&=\frac{\pi^{\frac{n}{2}}\Gamma(\frac{n}{2})}{\Gamma(s+\frac{n}{2}-1)\Gamma(\frac{n}{2}-s+1)}
\frac{z^{2(s-1)}}{(|y|^2+z^2)^{s+\frac{n}{2}-1}}\int_0^\infty\frac{\varsigma^{s+\frac{n}{2}-2}}{(1+\varsigma)^{\frac{n}{2}}}d\varsigma\\
&=\frac{\pi^{\frac{n}{2}}\Gamma(1-s)}{\Gamma(\frac{n}{2}-s+1)}
\frac{z^{2(s-1)}}{(|y|^2+z^2)^{s+\frac{n}{2}-1}},
\end{align*}
where we also substituted $\tau=r^2$  and used the identity \eqref{Beta-Identity-1}, and also $\varsigma=\frac{|y|^2+z^2}{z^2}\frac{t}{1-t}$ and  \eqref{Beta-Identity-1} again.
It follows that the  Euclidean  kernel of the operator $\Lambda^{-(2-2s)}\mathcal{P}^{(1-s)}_z$ is
\begin{align}\label{kernel}
\frac{\Gamma(\frac{n}{2}+s-1)}{2^{2-2s}\pi^{\frac{n}{2}}\Gamma(1-s)}\frac{1}{(|y|^2+z^2)^{s+\frac{n}{2}-1}}.
\end{align}
Thus, the Euclidean kernel of the operator $\Lambda^{-(2-2s)}(I-\mathcal{P}^{(1-s)}_z)$ is
\begin{align*}
\frac{\Gamma(\frac{n}{2}+s-1)}{2^{2-2s}\pi^{\frac{n}{2}}\Gamma(1-s)}\Big[\frac{1}{|y|^{n-2+2s}}-\frac{1}{(|y|^2+z^2)^{s+\frac{n}{2}-1}}\Big].
\end{align*}
Then, by a differentiation,  the Euclidean kernel of the operator $\Lambda^{2s-1}\mathcal{R}(I-\mathcal{P}^{(1-s)}_z)$ is
\begin{align*}
K_z(y):=\frac{2^{2s-1}\Gamma(\frac{n}{2}+s)}{\pi^{\frac{n}{2}}\Gamma(1-s)}\Big(\frac{y}{|y|^{n+2s}}-\frac{y}{(|y|^2+z^2)^{s+\frac{n}{2}}}\Big).
\end{align*}
The periodic kernel of the operator $\Lambda^{2s-1}\mathcal{R}(I-\mathcal{P}^{(1-s)}_z)$  on $\mathbb{T}^n$ is its periodization
\begin{align*}
k_z(y)
=\sum_{k\in\mathbb{Z}^n}K_z(y+2\pi k).
\end{align*}
By the oddness of the kernel $K_z$, the Cauchy-Schwarz inequality and \eqref{Singular-integral-representation}, we derive that
\begin{eqnarray}\label{Key-inequality-2-proof}
\begin{split}
|\Lambda^{2s-1}\mathcal{R}(f-\mathcal{P}^{(1-s)}_zf)(x)|
&=\Big|\int_{\mathbb{R}^n}K_z(y)(f(x-y)-f(x))dy\Big|\\
&\leq\Big[\int_{\mathbb{R}^n}|K_z(y)|^2|y|^{n+2s}dy\Big]^{\frac12}\Big[\int_{\mathbb{R}^n}\frac{|f(x-y)-f(x)|^2}{|y|^{n+2s}}dy\Big]^{\frac12}\\
&=C_{n,s}\Big(\int_{\mathbb{R}^n}|K_z(y)|^2|y|^{n+2s}dy\Big)^{\frac12}\sqrt{\Gamma_s(f)(x)}.
\end{split}
\end{eqnarray}
We note that, for any $y\neq0$ and $z>0$,
\begin{align}\label{Kernel-estiamte}
|K_z(y)|
\leq\min\Big\{\frac{C_{n,s}}{|y|^{n+2s-1}},C_{n,s}\frac{z^2}{|y|^{n+2s+1}}\Big\}.
\end{align}
Indeed, for any $y\neq0$ and $z>0$, we have that
\begin{align*}
|K_z(y)|
&=\frac{2^{2s-1}\Gamma(\frac{n}{2}+s)}{\pi^{\frac{n}{2}}\Gamma(1-s)}|y|\Big[\frac{1}{|y|^{n+2s}}-\frac{1}{(|y|^2+z^2)^{\frac{n}{2}+s}}\Big]\\
&\leq\frac{2^{2s-1}\Gamma(\frac{n}{2}+s)}{\pi^{\frac{n}{2}}\Gamma(1-s)}|y|^{-n-2s+1}.
\end{align*}
On the other hand, by the mean value theorem, we also have that
\begin{align*}
|K_z(y)|
&=\frac{2^{2s-1}\Gamma(\frac{n}{2}+s)}{\pi^{\frac{n}{2}}\Gamma(1-s)}|y|\Big(\frac{1}{|y|^{n+2s}}-\frac{1}{(|y|^2+z^2)^{\frac{n}{2}+s}}\Big)\\
&=\frac{2^{2s-1}\Gamma(\frac{n}{2}+s+1)}{\pi^{\frac{n}{2}}\Gamma(1-s)}|y|\int_0^1\frac{z^2}{(|y|^2+\tau z^2)^{\frac{n}{2}+s+1}}d\tau\\
&\leq\frac{2^{2s-1}\Gamma(\frac{n}{2}+s+1)}{\pi^{\frac{n}{2}}\Gamma(1-s)}\frac{z^2}{|y|^{n+2s+1}},
\end{align*}
which is the desired bound \eqref{Kernel-estiamte}.

Consequently, we can bound the last integral in \eqref{Key-inequality-2-proof} as
\begin{align*}
\int_{\mathbb{R}^n}|K_z(y)|^2|y|^{n+2s}dy
&\leq\int_{|y|\leq z}|K_z(y)|^2|y|^{n+2s}dy+\int_{|y|>z}|K_z(y)|^2|y|^{n+2s}dy\\
&\leq C_{n,s}\int_{|y|\leq z}\frac{|y|^{n+2s}}{|y|^{2n+4s-2}}dy+C_{n,s}z^4\int_{|y|> z}\frac{|y|^{n+2s}}{|y|^{2n+4s+2}}dy\\
&\leq C_{n,s}\Big(\int_0^zr^{1-2s}dr+z^4\int_z^\infty r^{-3-2s}dr\Big)\\
& \leq C_{n,s}z^{2-2s},
\end{align*}
which together with \eqref{Key-inequality-2-proof} gives \eqref{Key-inequality-2}.
The proof of Lemma \ref{Key} is finished.
\hfill\hfill$\square$\vskip12pt
\begin{remark}
From the proof of the  estimate \eqref{Key-inequality-2}, we will see that, for the case of $n=2$,
\begin{align}\label{2-Key-inequality-2}
\Big|\Lambda^{2s-1}\mathcal{R}^\bot(f-\mathcal{P}^{(1-s)}_zf)(x)\Big|
\leq C_{s}\sqrt{z^{2-2s}\Gamma_s(f)(x)}.
\end{align}
\end{remark}
\begin{remark}
The special cases of \eqref{Key-inequality-1} with $n=2, s=\frac12$ and \eqref{2-Key-inequality-2} with $s=\frac12$ were established by Caselli in \cite{[Caselli]}, whose proof was based on a pointwise representation of the Leibniz commutator $\Gamma_{\frac12}(f)$ for the half-Laplacian $\Lambda$:
\begin{align*}
\Gamma_{1/2}(f)(x)=\int_0^\infty \mathcal{P}^{(\frac12)}_z(|\widetilde{\nabla}\mathcal{P}^{(\frac12)}_zf(\cdot,z)|^2)(x)dz,
\end{align*}
where $\widetilde{\nabla}=(\nabla_x,\partial_z)$, the semigroup property and the evolution equation for the Poisson semigroup $\mathcal{P}^{(\frac12)}_z=e^{-z\Lambda}$. For $s\in(0,\frac12)\cup(\frac12,1)$, the pointwise identity for the Leibniz commutator $\Gamma_s(f)$ \cite{[Caselli-Gennaioli]}:
\begin{align*}
\Gamma_s(f)(x)=\frac{2^{2s-1}\Gamma(s)}{\Gamma(1-s)}\int_0^\infty \mathcal{P}^{(s)}_z(|\widetilde{\nabla}\mathcal{P}^{(s)}_zf(\cdot,z)|^2)(x)z^{1-2s}dz.
\end{align*}
still holds. However, in this case, the required semigroup properties and the satisfied evolution equation no longer exist.
Here our unified proof of the key inequalities \eqref{Key-inequality-1}, \eqref{Key-inequality-2} and \eqref{2-Key-inequality-2} is based on the singular integral representation \eqref{Singular-integral-representation}.
\end{remark}
\subsection{The finite difference and gradient estimates}
We now use the key estimates \eqref{Key-inequality-1} and \eqref{2-Key-inequality-2} on the Leibniz commutator along with the fractional Poisson kernel estimates in Lemma \ref{Estimate-Fractional-Poisson} to derive the finite difference and gradient estimates.

For finite difference, we identify functions on $\mathbb{T}^2$ with their $2\pi$-periodic extensions to $\mathbb{R}^2$, and for $h\in\mathbb{R}^2$, we write
\begin{align*}
\tau_h\theta(x)=\theta(x+h)-\theta(x).
\end{align*}
The estimates collected in the following corollary are already contained, in essentially equivalent form, in the nonlinear lower bounds in \cite{[Constantin-Vicol]}. Here we give a short unified derivation from the two key estimates \eqref{Key-inequality-1} and \eqref{2-Key-inequality-2} and the classical singular integral representation \eqref{Singular-integral-representation} for the Leibniz commutator.
\begin{corollary}\label{main-estimate}
Let $\theta\in C^\infty(\mathbb{T}^2)$ be non-constant. Let $u=\Lambda^{\alpha-1}\mathcal{R}^\bot\theta$
with $\alpha\in(0,2)$.
Then, for any $h\in\mathbb{R}^2\backslash\{0\}$ and any $z>0$,
\begin{align}\label{Leibniz-solution-difference}
\Gamma_{\alpha/2}(\tau_h\theta)(x)\geq C_\alpha\frac{|\tau_h\theta(x)|^{2+\alpha}}{\|\theta\|^\alpha_{L^\infty}|h|^\alpha},
\end{align}
\begin{align}\label{difference-velocity}
|\tau_hu(x)|\leq C_\alpha \Big[\sqrt{z^{2-\alpha}\Gamma_{\alpha/2}(\tau_h\theta)(x)}
+\frac{|h|\|\theta\|_{L^\infty}}{z^{\alpha}}\Big],
\end{align}
Moreover,
\begin{align}\label{Leibniz-gradient-Holder}
\Gamma_{\alpha/2}(\nabla\theta)(x)
\geq
C_{\alpha,\beta}\frac{|\nabla\theta(x)|^{2+\frac{\alpha}{1-\beta}}}{[\theta]^{\frac{\alpha}{1-\beta}}_{C^\beta}},~{\rm for~ any~} \beta\in(0,1),
\end{align}
\begin{align}\label{velocity-gradient-Holder}
|\nabla u(x)|\leq C_{\alpha,\beta} \Big[\sqrt{z^{2-\alpha}\Gamma_{\alpha/2}(\nabla\theta)(x)}
+ \frac{[\theta]_{C^\beta}}{z^{\alpha-\beta}}\Big],~{\rm for~ any~} \beta\in(0,\min\{\alpha,1\}).
\end{align}
\end{corollary}
\begin{remark}
The case $\alpha=1$ in Corollary \ref{main-estimate} was proved by Caselli in \cite{[Caselli]}. Moreover, the same results hold for the general multi-dimensional case, where the velocity $u=\Lambda^{\alpha-1}\mathcal{R}\theta$ for $\theta\in C^\infty(\mathbb{T}^n)$ with $n\geq2$ and $\alpha\in(0,2)$.
\end{remark}
\textbf{Proof of Corollary \ref{main-estimate}.}
By virtue of \eqref{Key-inequality-1} applied to $f=\tau_h\theta$, we have
\begin{align*}
\Gamma_{\alpha/2}(\tau_h\theta)(x)\geq C_\alpha\frac{|\tau_h\theta(x)-\mathcal{P}^{(\frac{\alpha}{2})}_{2R}(\tau_h\theta)(x)|^2}{ R^{\alpha}}.
\end{align*}
Since $\mathcal{P}^{(\frac{\alpha}{2})}_{2R}(\tau_h\theta)=\tau_h\mathcal{P}^{(\frac{\alpha}{2})}_{2R}\theta$, the $L^\infty$ estimate in \eqref{Gradient-L-infinity-Poisson} gives that
\begin{align*}
|\mathcal{P}^{(\frac{\alpha}{2})}_{2R}(\tau_h\theta)(x)|
\leq|h|\|\nabla\mathcal{P}^{(\frac{\alpha}{2})}_{2R}\theta\|_{L^\infty}
\leq C_\alpha\frac{|h|\|\theta\|_{L^\infty}}{2R}.
\end{align*}
If $\tau_h\theta(x)=0$, there is nothing to prove. Otherwise, choose
\begin{align*}
R=C_\alpha\frac{|h|\|\theta\|_{L^\infty}}{|\tau_h\theta(x)|}>0
\end{align*}
to ensure
\begin{align*}
|\mathcal{P}^{(\frac{\alpha}{2})}_{2R}(\tau_h\theta)(x)|\leq\frac{1}{2}|\tau_h\theta(x)|,
\end{align*}
and hence
\begin{align*}
\Gamma_{\alpha/2}(\tau_h\theta)(x)\geq C_\alpha\frac{|\tau_h\theta(x)|^2}{ R^{\alpha}}= C_\alpha\frac{|\tau_h\theta(x)|^{2+\alpha}}{\|\theta\|^\alpha_{L^\infty}|h|^\alpha},
\end{align*}
which is exactly \eqref{Leibniz-solution-difference}.

Next we split
\begin{align*}
\tau_hu(x)=\Lambda^{\alpha-1}\mathcal{R}^\bot(\tau_h\theta-\mathcal{P}^{(1-\frac{\alpha}{2})}_z\tau_h\theta)
+\tau_h\Lambda^{\alpha-1}\mathcal{R}^\bot\mathcal{P}^{(1-\frac{\alpha}{2})}_z\theta.
\end{align*}
Then by \eqref{2-Key-inequality-2} and the $L^\infty$ estimate in \eqref{Velocity-L-infinity-Poisson}, we estimate $\tau_hu(x)$ as
\begin{align*}
|\tau_hu(x)|
&\leq|\Lambda^{\alpha-1}\mathcal{R}^\bot(\tau_h\theta-\mathcal{P}^{(1-\frac{\alpha}{2})}_z\tau_h\theta)(x)|
+|\tau_h\Lambda^{\alpha-1}\mathcal{R}^\bot\mathcal{P}^{(1-\frac{\alpha}{2})}_z\theta(x)|\\
&\leq C_\alpha\sqrt{z^{2-\alpha}\Gamma_{\alpha/2}(\tau_h\theta)(x)}+|h|\|\nabla\Lambda^{\alpha-1}\mathcal{R}^\bot\mathcal{P}^{(1-\frac{\alpha}{2})}_z\theta\|_{L^\infty}\\
&\leq C_\alpha \Big[\sqrt{z^{2-\alpha}\Gamma_{\alpha/2}(\tau_h\theta)(x)}
+\frac{|h|\|\theta\|_{L^\infty}}{z^{\alpha}}\Big],
\end{align*}
which is the desired \eqref{difference-velocity}.

For the gradient estimate, we can argue similarly. By \eqref{Key-inequality-1} again, we have
\begin{align*}
\Gamma_{\alpha/2}(\nabla\theta)(x)\geq C_\alpha\frac{|\nabla\theta(x)-\mathcal{P}^{(1-\frac{\alpha}{2})}_{2R}(\nabla\theta)(x)|^2}{ R^\alpha}.
\end{align*}
If $g:=|\nabla\theta(x)|=0$, the lower bound is trivial. Otherwise, we have $[\theta]_{C^\beta}>0$ and by the H\"{o}lder estimate in \eqref{Gradient-L-infinity-Poisson}
\begin{align*}
|\mathcal{P}^{(\frac{\alpha}{2})}_{2R}(\nabla\theta)(x)|
=|\nabla\mathcal{P}^{(\frac{\alpha}{2})}_{2R}\theta(x)|
\leq C_{\alpha,\beta}\frac{[\theta]_{C^\beta}}{R^{1-\beta}}.
\end{align*}
Choose
\begin{align*}
R=\Big(\frac{2C_{\alpha,\beta}[\theta]_{C^\beta}}{|\nabla\theta(x)|}\Big)^{\frac{1}{1-\beta}}>0
\end{align*}
such that
\begin{align*}
|\mathcal{P}^{(\frac{\alpha}{2})}_{2R}(\nabla\theta)(x)|
\leq \frac{1}{2}|\nabla\theta(x)|.
\end{align*}
Thus
\begin{align*}
\Gamma_{\alpha/2}(\nabla\theta)(x)
\geq C_{\alpha,\beta}\frac{|\nabla\theta(x)|^2}{ R^\alpha}
=C_{\alpha,\beta}\frac{|\nabla\theta(x)|^{2+\frac{\alpha}{1-\beta}}}{[\theta]^{\frac{\alpha}{1-\beta}}_{C^\beta}},
\end{align*}
which proves \eqref{Leibniz-gradient-Holder}.

Finally, we split
\begin{align*}
\nabla u(x)=\Lambda^{\alpha-1}\mathcal{R}^\bot\nabla\theta=\Lambda^{\alpha-1}\mathcal{R}^\bot(\nabla\theta-\mathcal{P}^{(1-\frac{\alpha}{2})}_z\nabla\theta)
+\nabla\Lambda^{\alpha-1}\mathcal{R}^\bot\mathcal{P}^{(1-\frac{\alpha}{2})}_z\theta.
\end{align*}
Thus, by \eqref{2-Key-inequality-2} and the H\"{o}lder estimate in \eqref{Velocity-L-infinity-Poisson}, we obtain that
\begin{align*}
|\nabla u(x)|
&\leq|\Lambda^{\alpha-1}\mathcal{R}^\bot(\nabla\theta-\mathcal{P}^{(1-\frac{\alpha}{2})}_z\nabla\theta)(x)|
+|\nabla\Lambda^{\alpha-1}\mathcal{R}^\bot\mathcal{P}^{(1-\frac{\alpha}{2})}_z\theta(x)|\\
&\leq C_\alpha\sqrt{z^{2-\alpha}\Gamma_{\alpha/2}(\nabla\theta)(x)}+C_{\alpha,\beta}\frac{[\theta]_{C^\beta}}{z^{\alpha-\beta}}.
\end{align*}
The proof of Corollary \ref{main-estimate} is finished.
\hfill\hfill$\square$\vskip12pt
\section{Proof of the main theorem}
\textbf{Proof of Theorem \ref{Global-Regularity}.} We divide the proof into three steps.

\textbf{Step 1. The finite difference maximum principle.}
We now use the two finite difference estimates in Corollary \ref{main-estimate} to obtain a uniform H\"{o}lder bound in time for $\theta$. All estimates below are first made on the maximal interval $[0,T_{{\rm max}})$ of existence of a smooth solution, and the bounds are independent of the endpoint $T_{\rm max}$. We study the finite difference
\begin{align*}
\vartheta(x,h,t)=\frac{\tau_h\theta(x,t)}{|h|^\beta},~x\in\mathbb{T}^2,~~h\in\mathbb{R}^2\setminus\{0\}.
\end{align*}
Let $\beta\in(0,1)$ to be chosen later. By the maximum principle, we have that
\begin{align}\label{L-infinity-conserved}
\sup_{t\in[0,T_{max})}\|\theta(t)\|_{L^\infty}=\|\theta_0\|_{L^\infty}.
\end{align}
If $\theta_0$ is constant there is nothing to prove, hence we assume $\|\theta_0\|_{L^\infty}>0$ and $[\theta_0]_{C^\beta}>0$ throughout the proof. Subtracting the equation \eqref{M-SQG} at $x+h$ and $x$ yields
\begin{align*}
\mathcal{L}_\alpha(\tau_h\theta):=(\partial_t+u(x)\cdot \nabla_x+\tau_hu(x)\cdot\nabla_h+\Lambda_x^\alpha)(\tau_h\theta)=0.
\end{align*}
Some straightforward computations give that
\begin{align*}
\mathcal{L}_\alpha(\vartheta^2)
&=\mathcal{L}_\alpha\Big(\frac{|\tau_h\theta(x,t)|^2}{|h|^{2\beta}}\Big)\\
&=\frac{1}{|h|^{2\beta}}(\partial_t+u\cdot \nabla_x+\Lambda_x^\alpha)|\tau_h\theta|^2+\tau_hu\cdot\nabla_h\Big(\frac{|\tau_h\theta|^2}{|h|^{2\beta}}\Big)\\
&=\frac{1}{|h|^{2\beta}}(\partial_t+u\cdot \nabla_x+\tau_hu\cdot\nabla_h)|\tau_h\theta|^2
+\frac{1}{|h|^{2\beta}}\Lambda_x^\alpha(|\tau_h\theta|^2)+\tau_hu\cdot\nabla_h(|h|^{-2\beta})|\tau_h\theta|^2\\
&=\frac{2\tau_h\theta}{|h|^{2\beta}}(\partial_t+u\cdot \nabla_x+\tau_hu\cdot\nabla_h)\tau_h\theta
+\frac{1}{|h|^{2\beta}}\Lambda_x^\alpha(|\tau_h\theta|^2)+\tau_hu\cdot\nabla_h(|h|^{-2\beta})|\tau_h\theta|^2\\
&=\frac{2\tau_h\theta}{|h|^{2\beta}}\mathcal{L}_\alpha(\tau_h\theta)
-\frac{2}{|h|^{2\beta}}\Gamma_{\alpha/2}(\tau_h\theta)+\tau_hu\cdot\nabla_h(|h|^{-2\beta})|\tau_h\theta|^2\\
&=-2\frac{\Gamma_{\alpha/2}(\tau_h\theta)}{|h|^{2\beta}}+\tau_hu\cdot\nabla_h(|h|^{-2\beta})|\tau_h\theta|^2,
\end{align*}
where in the last identity we used $\mathcal{L}_\alpha(\tau_h\theta)=0$.
By virtue of \eqref{Infimum-1} and \eqref{L-infinity-conserved}, we choose
\begin{align*}
z=\Big(\frac{2\alpha |h|\|\theta\|_{L^\infty}}{(2-\alpha)\sqrt{\Gamma_{\alpha/2}(\tau_h\theta)(x)}}\Big)^{\frac{2}{2+\alpha}}>0
\end{align*}
to optimize the right-hand side of \eqref{difference-velocity} to derive that
\begin{align*}
|\tau_hu(x)|
&\leq C_\alpha (\Gamma_{\alpha/2}(\tau_h\theta))^{\frac{\alpha}{2+\alpha}}|h|^{\frac{2-\alpha}{2+\alpha}}\|\theta\|^{\frac{2-\alpha}{2+\alpha}}_{L^\infty}\\
&\leq C_\alpha \|\theta_0\|_{L^\infty}^{\frac{2-\alpha}{2+\alpha}}|h|^{\frac{2-\alpha}{2+\alpha}}(\Gamma_{\alpha/2}(\tau_h\theta))^{\frac{\alpha}{2+\alpha}}.
\end{align*}
Moreover, by \eqref{Leibniz-solution-difference} and \eqref{L-infinity-conserved}, we also have that
\begin{align*}
|\tau_h\theta|^2
&\leq C_\alpha \|\theta\|^{\frac{2\alpha}{2+\alpha}}|h|^{\frac{2\alpha}{2+\alpha}}(\Gamma_{\alpha/2}(\tau_h\theta))^{\frac{2}{2+\alpha}}\\
&\leq C_\alpha \|\theta_0\|_{L^\infty}^{\frac{2\alpha}{2+\alpha}}|h|^{\frac{2\alpha}{2+\alpha}}(\Gamma_{\alpha/2}(\tau_h\theta))^{\frac{2}{2+\alpha}}.
\end{align*}
Hence, we obtain that
\begin{align*}
|\tau_hu\cdot\nabla_h(|h|^{-2\beta})||\tau_h\theta|^2
\leq2\beta\frac{|\tau_hu||\tau_h\theta|^2}{|h|^{2\beta+1}}
\leq C_\alpha\beta \|\theta_0\|_{L^\infty}\frac{\Gamma_{\alpha/2}(\tau_h\theta)}{|h|^{2\beta}}.
\end{align*}
Choosing
\begin{align}\label{Holder-index}
\beta=\min\Big\{\frac{\alpha}{2},\frac{1}{2C_\alpha \|\theta_0\|_{L^\infty}}\Big\}
\end{align}
gives that
\begin{align*}
\mathcal{L}_\alpha(\vartheta^2)
\leq-2\frac{\Gamma_{\alpha/2}(\tau_h\theta)}{|h|^{2\beta}}+\frac{\Gamma_{\alpha/2}(\tau_h\theta)}{|h|^{2\beta}}
=-\frac{\Gamma_{\alpha/2}(\tau_h\theta)}{|h|^{2\beta}}
\leq0.
\end{align*}
For every \(T<T_{\max}\) fixed, we apply Lemma~\ref{lem:joint-maximum} on \([0,T]\) with
\[
w=\vartheta^2,\qquad b=u,\qquad c=\tau_h u.
\]
Indeed, smoothness gives
\[
 \sup_{x\in \mathbb{T}^2, t\in [0,T]} \vartheta^2(x,h,t)=O(|h|^{2-2\beta})\to 0
 \qquad\text{as }h\to0,
\]
Thus $\vartheta^2$ extends continuously to $h=0$ by setting $\vartheta^2(x,0,t)=0$.
Moreover, \eqref{L-infinity-conserved} gives
\[
  \sup_{x\in \mathbb{T}^2, t\in [0,T]} v^2(x,h,t)
 \le \frac{4\|\theta_0\|^2_{L^\infty}}{|h|^{2\beta}}
 \to0
 \qquad\text{as }|h|\to\infty,
\]
Hence, by Lemma \ref{lem:joint-maximum} and letting $T \uparrow T_{\max}$, we obtain that
\begin{align*}
\sup_{x\in\mathbb{T}^2,h\in\mathbb{R}^2}\vartheta^2(x,h,t)\leq\sup_{x\in\mathbb{T}^2,h\in\mathbb{R}^2}\vartheta^2(x,h,0),~{\rm for~any}~t\in[0,T_{\rm max}).
\end{align*}
Note that
\begin{align*}
\sup_{x\in\mathbb{T}^2,h\in\mathbb{R}^2}\frac{|\tau_h\theta(x,t)|}{|h|^\beta}=[\theta(t)]_{C^\beta}.
\end{align*}
Then we finally obtain that
\begin{align}\label{Holder-Control}
\sup_{t\in[0,T_{\rm max})}[\theta(t)]_{C^\beta}\leq [\theta_0]_{C^\beta}.
\end{align}
\textbf{Step 2. From H\"{o}lder control to a gradient bound.}
We now derive a uniform Lipschitz bound of the solution from the H\"{o}lder control. Throughout this step, we fix the H\"{o}lder exponent $\beta\in(0,1)$ given by \eqref{Holder-index}.

Differentiating the equation \eqref{M-SQG}, taking the scalar product with $\nabla\theta$, and using the definition of $\Gamma_\alpha$ componentwise, gives
\begin{eqnarray}\label{Differential-inequality}
\begin{split}
\frac12(\partial_t+u\cdot\nabla+\Lambda^\alpha)|\nabla\theta|^2
&=-\sum_{1\leq i,j\leq2}\partial_iu_j\partial_i\theta\partial_j\theta-\sum^2_{ i =1}\Gamma_{\alpha/2}(\partial_i\theta)\\
&\leq|\nabla u||\nabla\theta|^2-\Gamma_{\alpha/2}(\nabla\theta).
\end{split}
\end{eqnarray}
By virtue of  \eqref{Infimum-2} and \eqref{Holder-Control}, we choose
\begin{align*}
z=\Big(\frac{2(\alpha-\beta) [\theta]_{C^\beta}}{(2-\alpha)\sqrt{\Gamma_{\alpha/2}(\nabla\theta)(x)}}\Big)^{\frac{2}{2+\alpha-2\beta}}>0
\end{align*}
to optimize the right-hand side of \eqref{velocity-gradient-Holder} to derive that
\begin{align*}
|\nabla u|
&\leq C_{\alpha,\beta}
(\Gamma_{\alpha/2}(\nabla\theta))^{\frac{\alpha-\beta}{2+\alpha-2\beta}}
[\theta]^{\frac{2-\alpha}{2+\alpha-2\beta}}_{C^\beta}\\
&\leq
C_{\alpha,\beta}
[\theta_0]^{\frac{2-\alpha}{2+\alpha-2\beta}}_{C^\beta}(\Gamma_{\alpha/2}(\nabla\theta))^{\frac{\alpha-\beta}{2+\alpha-2\beta}}.
\end{align*}
Moreover, by \eqref{Leibniz-gradient-Holder} along with \eqref{Holder-Control}, we also have that
\begin{align*}
|\nabla\theta|^2
&\leq C_{\alpha,\beta}(\Gamma_{\alpha/2}(\nabla\theta))^{\frac{2(1-\beta)}{2+\alpha-2\beta}}
[\theta]^{\frac{2\alpha}{2+\alpha-2\beta}}_{C^\beta}\\
&\leq C_{\alpha,\beta}[\theta_0]^{\frac{2\alpha}{2+\alpha-2\beta}}_{C^\beta}(\Gamma_{\alpha/2}(\nabla\theta))^{\frac{2(1-\beta)}{2+\alpha-2\beta}}.
\end{align*}
Hence, by Young's inequality with a pair of exponents $\Big(\frac{2+\alpha-2\beta}{2+\alpha-3\beta},\frac{2+\alpha-2\beta}{\beta}\Big)\in(1,\infty)^2$,
we obtain that
\begin{align*}
|\nabla u||\nabla\theta|^2
&\leq C_{\alpha,\beta}
[\theta_0]^{\frac{2+\alpha}{2+\alpha-2\beta}}(\Gamma_{\alpha/2}(\nabla\theta))^{\frac{2+\alpha-3\beta}{2+\alpha-2\beta}}\\
&\leq\frac12\Gamma_{\alpha/2}(\nabla\theta)+C_{\alpha,\beta}[\theta_0]^{\frac{2+\alpha}{\beta}}_{C^\beta},
\end{align*}
which along with \eqref{Differential-inequality}, \eqref{Leibniz-gradient-Holder} and \eqref{Holder-Control} gives that
\begin{eqnarray}\label{negative}
\begin{split}
\frac12(\partial_t+u\cdot\nabla+\Lambda^\alpha)|\nabla\theta|^2
&\leq-\frac12\Gamma_{\alpha/2}(\nabla\theta)+C_{\alpha,\beta}[\theta_0]^{\frac{2+\alpha}{\beta}}_{C^\beta}\\
&\leq-\frac{C_\beta}{2}\frac{|\nabla\theta(x)|^{2+\frac{\alpha}{1-\beta}}}{[\theta_0]^{\frac{\alpha}{1-\beta}}_{C^\beta}}
+C_{\alpha,\beta}[\theta_0]^{\frac{2+\alpha}{\beta}}_{C^\beta}\\
&=\frac{C_\beta}{[\theta_0]^{\frac{\alpha}{1-\beta}}_{C^\beta}}
\Big[\frac{C_{\alpha,\beta}}{C_\beta}[\theta_0]^{\frac{2+\frac{\alpha}{1-\beta}}{\beta}}_{C^\beta}
-\frac12|\nabla\theta(x)|^{2+\frac{\alpha}{1-\beta}}\Big]\\
&<0,
\end{split}
\end{eqnarray}
provided
\begin{align*}
|\nabla\theta(x)|>\Big(2\frac{C_{\alpha,\beta}}{C_\beta}\Big)^{\frac{1-\beta}{2(1-\beta)+\alpha}}[\theta_0]^{\frac{1}{\beta}}_{C^\beta}.
\end{align*}
Now we can conclude by an application of the maximum principle. For that purpose, we introduce a nondecreasing $C^2$ convex function $\phi:[0,\infty)\rightarrow[0,\infty)$ satisfying
\begin{eqnarray*}
\phi(r)
=
\begin{cases}
0,
&  \mbox{ ${\rm for}~ 0\leq r\leq\max\Big\{\|\nabla\theta_0\|^2_{L^\infty},\Big(2\frac{C_{\alpha,\beta}}{C_\beta}\Big)^{\frac{2(1-\beta)}{2(1-\beta)+\alpha}}[\theta_0]^{\frac{2}{\beta}}_{C^\beta}\Big\},$ }\\
{\rm positive},
& \mbox{ ${\rm otherwise}.$ } \\
\end{cases}
\end{eqnarray*}
Due to the convexity of $\phi$, we have the C\'{o}rdoba-C\'{o}rdoba inequality (see e.g., \cite{[Constantin]})
\begin{align*}
\phi'(|\nabla\theta|^2)\Lambda^\alpha(|\nabla\theta|^2)\geq\Lambda^\alpha(\phi(|\nabla\theta|^2)).
\end{align*}
Thus, we may multiply \eqref{negative} by $\phi'(|\nabla\theta|^2)$ to compute that
\begin{align*}
(\partial_t+u\cdot\nabla+\Lambda^\alpha)\phi(|\nabla\theta|^2)
&=\phi'(|\nabla\theta|^2)(\partial_t+u\cdot\nabla+\Lambda^\alpha)|\nabla\theta|^2\\
&\ \ \ \
+\Lambda^\alpha(\phi(|\nabla\theta|^2))-\phi'(|\nabla\theta|^2)\Lambda^\alpha(|\nabla\theta|^2)\\
&\leq\phi'(|\nabla\theta|^2)(\partial_t+u\cdot\nabla+\Lambda^\alpha)|\nabla\theta|^2\\
&\leq\frac{C_\beta\phi'(|\nabla\theta|^2)}{[\theta_0]^{\frac{\alpha}{1-\beta}}_{C^\beta}}
\Big[2\frac{C_{\alpha,\beta}}{C_\beta}[\theta_0]^{\frac{2+\frac{\alpha}{1-\beta}}{\beta}}_{C^\beta}
-|\nabla\theta(x)|^{2+\frac{\alpha}{1-\beta}}\Big]\\
&\leq0,
\end{align*}
where in the last inequality we used the fact that $\phi'$ is supported in the region where \eqref{negative} holds.
Then, the maximum principle implies $\phi(|\nabla\theta|^2)\equiv0$, which along with the choice of $\phi$ yields that
\begin{align*}
\sup_{0\leq t<T_{\rm max}}\|\nabla\theta(t)\|_{L^\infty}\leq \max\Big\{\|\nabla\theta_0\|_{L^\infty},\Big(2\frac{C_{\alpha,\beta}}{C_\beta}\Big)^{\frac{1-\beta}{2(1-\beta)+\alpha}}[\theta_0]^{\frac{1}{\beta}}_{C^\beta}\Big\}.
\end{align*}
Moreover, since
\begin{align*}
[\theta_0]_{C^\beta}\leq (\rm diam(\mathbb{T}^2))^{1-\beta}\|\nabla\theta_0\|_{L^\infty}
\end{align*}
and $\beta$ has been chosen as \eqref{Holder-index} depending only on $\alpha$ and $\|\theta_0\|_{L^\infty}$, the uniform bound for $\|\nabla\theta(t)\|_{L^\infty}$ depends only on $\alpha$, $\|\theta_0\|_{L^\infty}$ and $\|\nabla\theta_0\|_{L^\infty}$.

\textbf{Step 3. Global regularity.}
Let $[0,T_{\rm max})$ be the maximal interval of existence of the classical solution. The preceding argument gives the uniform estimate
\begin{align*}
\sup_{0\leq t<T_{\rm max}}\|\nabla\theta(t)\|_{L^\infty}\leq C(\alpha,\|\theta_0\|_{L^\infty},\|\nabla\theta_0\|_{L^\infty}).
\end{align*}
The continuation criterion for modified critical SQG in Lemma \ref{local} therefore allows the solution to be continued past any finite $T_{\rm max}$. Hence $T_{\rm max}=+\infty$, and the proof of Theorem \ref{Global-Regularity} is finished. \hfill\hfill$\square$\vskip12pt
\section{Appendix}
\label{appendix}
In this appendix, we first give the following lemma, whose case $\alpha=1$ was established in \cite{[Caselli]}.
\begin{lemma}\label{lem:joint-maximum}
Let $T>0$ and
\[
 b,c:\mathbb{T}^2\times(\R^2\setminus\{0\})\times[0,T]\to\mathbb{R}^2
\]
be continuous. Suppose that
\[
 w:\mathbb{T}^2\times\R^2\times[0,T]\to[0,\infty)
\]
is continuous, and that on
$\mathcal{U} := \mathbb{T}^2\times(\R^2\setminus\{0\})\times(0,T]$ it is smooth. Assume
\begin{equation}\label{eq:joint-subsolution}
\bigl(\partial_t+b\cdot\nabla_x+c\cdot\nabla_h+\Lambda^\alpha_x\bigr)w
 \le 0 \qquad \mbox{in } \, \mathcal{U} ,
\end{equation}
with $0<\alpha<2$, and that
\begin{equation}
 \lim_{|h|\to 0}
 \sup_{\substack{x\in\mathbb{T}^2, t\in[0,T] }}w(x,h,t) =0,    \qquad
 \lim_{|h|\to \infty}
 \sup_{\substack{x\in\mathbb{T}^2, t\in[0,T]}}w(x,h,t) =0.
 \label{eq: limits w}
\end{equation}
Then
\begin{equation}\label{eq:joint-maximum}
 \sup_{x\in\mathbb{T}^2,\,h\in\R^2}w(x,h,t)
 \le
 \sup_{x\in\mathbb{T}^2,\,h\in\R^2}w(x,h,0),
 \qquad 0\le t\le T.
\end{equation}
\end{lemma}

\textbf{Proof.}
Let
\[
 M_0:=\sup_{x\in\mathbb{T}^2,\,h\in\R^2} w(x,h,0)  .
\]
Suppose that \eqref{eq:joint-maximum} fails at some time $T_0\in(0,T]$, that is
\begin{equation*}
     \sup_{x\in\mathbb{T}^2,\,h\in\R^2} w(x,h, T_0)
 > M_0 ,
\end{equation*}
and define $w_\varepsilon := w- \varepsilon t$. By \eqref{eq: limits w}, the maximum of
$w_\varepsilon$ on $\mathbb{T}^2\times\R^2\times[0,T_0]$ is attained at a point
$(x_*,h_*,t_*)$, and for $\varepsilon$ sufficiently small its value is still larger than $M_0$; hence $h_*\ne0$ and
$t_*>0$. At this maximum point
\[
 \Lambda^\alpha_x w_\varepsilon \ge 0, \qquad \nabla_x w_\varepsilon=0,
 \qquad
 \nabla_h w_\varepsilon=0,
 \qquad
 \partial_t w_\varepsilon\ge0,
\]
where at $t_*=T_0$ the last inequality is understood as a left
derivative.

Putting together the preceding inequalities, we obtain
\[
 \bigl(\partial_t+b\cdot\nabla_x+c\cdot\nabla_h
       +\Lambda^\alpha_x\bigr) w_\varepsilon(x_*,h_*,t_*)\ge0.
\]
On the other hand, \eqref{eq:joint-subsolution} gives everywhere with
$h\ne0$ and $t>0$
\[
 \bigl(\partial_t+b\cdot\nabla_x+c\cdot\nabla_h
       +\Lambda^\alpha_x\bigr) w_\varepsilon
 \le-\varepsilon<0,
\]
contradiction. \hfill\hfill$\square$\vskip12pt

We now give the proofs of  Lemmas \ref{Estimate-Fractional-Poisson} and \ref{Auxiliary-Infimum}.

\textbf{Proof of Lemma \ref{Estimate-Fractional-Poisson}.}
By \eqref{Fractional-Poisson-kernel}, we have
\begin{align*}
\nabla\mathcal{P}^{(s)}_zf(x)
=-\frac{2\Gamma(s+\frac{n}{2}+1)}{\pi^{\frac{n}{2}}\Gamma(s)}z^{2s}\int_{\mathbb{R}^n}\frac{x-y}{(|x-y|^2+z^2)^{s+\frac{n}{2}+1}}f(y)dy.
\end{align*}
Then, by H\"{o}lder's inequality, we have that
\begin{eqnarray}\label{Gradient-L-infinity}
\begin{split}
\|\nabla\mathcal{P}^{(s)}_{z}f\|_{L^\infty}
&\leq\frac{2\Gamma(s+\frac{n}{2}+1)}{\pi^{\frac{n}{2}}\Gamma(s)}z^{2s}\|f\|_{L^\infty}
\int_{\mathbb{R}^n}\frac{|x-y|}{(|x-y|^2+z^2)^{s+\frac{n}{2}+1}}dy\\
&=\frac{2\Gamma(s+\frac{n}{2}+1)}{\pi^{\frac{n}{2}}\Gamma(s)}
\frac{\|f\|_{L^\infty}}{z}\int_{\mathbb{R}^n}\frac{|y|}{(|y|^2+1)^{s+\frac{n}{2}+1}}dy\\
&=C_{n,s}\frac{\|f\|_{L^\infty}}{z}.
\end{split}
\end{eqnarray}
Furthermore, we rewrite $\nabla\mathcal{P}^{(s)}_zf(x)$ as
\begin{align*}
\nabla\mathcal{P}^{(s)}_zf(x)
=-\frac{2\Gamma(s+\frac{n}{2}+1)}{\pi^{\frac{n}{2}}\Gamma(s)}z^{2s}\int_{\mathbb{R}^n}\frac{x-y}{(|x-y|^2+z^2)^{s+\frac{n}{2}+1}}(f(y)-f(x))dy.
\end{align*}
It follows that
\begin{align*}
\|\nabla\mathcal{P}^{(s)}_zf(x)\|_{L^\infty}
&\leq\frac{2\Gamma(s+\frac{n}{2}+1)}{\pi^{\frac{n}{2}}\Gamma(s)}z^{2s}[f]_{C^\beta}\int_{\mathbb{R}^n}\frac{|x-y|^{1+\beta}}{(|x-y|^2+z^2)^{s+\frac{n}{2}+1}}dy\\
&=\frac{2\Gamma(s+\frac{n}{2}+1)}{\pi^{\frac{n}{2}}\Gamma(s)}\frac{[f]_{C^\beta}}{z^{1-\beta}}\int_{\mathbb{R}^n}\frac{|y|^{1+\beta}}{(|y|^2+1)^{s+\frac{n}{2}+1}}dy\\
&=C_{n,s,\beta}\frac{[f]_{C^\beta}}{z^{1-\beta}},
\end{align*}
which together with \eqref{Gradient-L-infinity} gives \eqref{Gradient-L-infinity-Poisson}.

Next we prove another estimate \eqref{Velocity-L-infinity-Poisson-Com}.
By \eqref{kernel} and direct differentiation, we can see that the Euclidean kernel of the operator $\Lambda^{2s-1}\mathcal{R}\mathcal{P}^{(1-s)}_z$ is
\begin{align*}
\frac{2^{2s-1}\Gamma(\frac{n}{2}+s)}{\pi^{\frac{n}{2}}\Gamma(1-s)}\frac{y}{(|y|^2+z^2)^{s+\frac{n}{2}}}.
\end{align*}
Thus, we can derive that
\begin{eqnarray}\label{Velocity-Gradient-L-infinity-1}
\begin{split}
|\nabla\Lambda^{2s-1}\mathcal{R}\mathcal{P}^{(1-s)}_zf(x)|
&=\frac{2^{2s-1}\Gamma(\frac{n}{2}+s)}{\pi^{\frac{n}{2}}\Gamma(1-s)}\Big|\int_{\mathbb{R}^n}\nabla_x\Big(\frac{x-y}{(|x-y|^2+z^2)^{s+\frac{n}{2}}}\Big)f(y)dy\Big|\\
&\leq C_{n,s}\int_{\mathbb{R}^n}\frac{|f(y)|}{(|x-y|^2+z^2)^{s+\frac{n}{2}}}dy\\
&\leq C_{n,s}\|f\|_{L^\infty}\int_{\mathbb{R}^n}\frac{dy}{(|y|^2+z^2)^{s+\frac{n}{2}}}\\
&=C_{n,s}\frac{\|f\|_{L^\infty}}{z^{2s}}\int_{\mathbb{R}^n}\frac{dy}{(1+|y|^2)^{s+\frac{n}{2}}}\\
&=C_{n,s}\frac{\|f\|_{L^\infty}}{z^{2s}}.
\end{split}
\end{eqnarray}
Furthermore,  we derive that
\begin{align*}
|\nabla\Lambda^{2s-1}\mathcal{R}\mathcal{P}^{(1-s)}_zf(x)|
&=\frac{2^{2s-1}\Gamma(\frac{n}{2}+s)}{\pi^{\frac{n}{2}}\Gamma(1-s)}
\Big|\int_{\mathbb{R}^n}\nabla_x\Big[\frac{x-y}{(|x-y|^2+z^2)^{s+\frac{n}{2}}}\Big](f(y)-f(x))dy\Big|\\
&\leq C_{n,s}[f]_{C^\beta}\int_{\mathbb{R}^n}\frac{|x-y|^\beta}{(|x-y|^2+z^2)^{s+\frac{n}{2}}}dy\\
&=C_{n,s}\frac{[f]_{C^\beta}}{z^{2s-\beta}}\int_{\mathbb{R}^n}\frac{|y|^\beta }{(1+|y|^2)^{s+\frac{n}{2}}}dy\\
&=C_{n,s,\beta}\frac{[f]_{C^\beta}}{z^{2s-\beta}},
\end{align*}
which along with \eqref{Velocity-Gradient-L-infinity-1} yields \eqref{Velocity-L-infinity-Poisson-Com}.
The proof of Lemma \ref{Estimate-Fractional-Poisson} is complete.
\hfill\hfill$\square$\vskip12pt

\textbf{Proof of Lemma \ref{Auxiliary-Infimum}.} We denote
\begin{align*}
f(z):=az^p+\frac{b}{z^q},~~~~~z\in(0,\infty).
\end{align*}
By direct differentiation, we have that
\begin{align*}
f'(z)
=\frac{ap}{z^{q+1}}\Big(z^{p+q}-\frac{bq}{ap}\frac{}{}\Big),~~~~~z\in(0,\infty),
\end{align*}
which shows that the function $f$ is strictly decreasing on $(0,(\frac{bq}{ap})^{\frac{1}{p+q}})$, and is strictly increasing on $((\frac{bq}{ap})^{\frac{1}{p+q}},\infty)$. Thus
\begin{align*}
\inf_{z>0}\Big(az^p+\frac{b}{z^q}\Big)
=f\Big(\Big(\frac{bq}{ap}\Big)^{\frac{1}{p+q}}\Big)=(p+q)\Big(\frac{a}{q}\Big)^{\frac{q}{p+q}}\Big(\frac{b}{p}\Big)^{\frac{p}{p+q}}.
\end{align*}
The proof of Lemma \ref{Auxiliary-Infimum} is finished.
\subsection*{Acknowledgment}
\addcontentsline{toc}{section}{Acknowledgments} \hskip\parindent
C. Liu was supported by the National Natural Science Foundation of China (Grant No. 12601423) and the Early-Career Young Scientists and Technologists Project of Jiangxi Province (Grant No. 20252BEJ730108).
W. Zhang was partially supported by the National Natural Science Foundation of China (Grant Nos. 12501301, 12671256).



\end{document}